\documentclass[11pt]{article}
\usepackage[letterpaper,margin=1in]{geometry}
\usepackage[T1]{fontenc}
\usepackage{amsmath,amsthm,mathtools}
\usepackage{newtxtext,newtxmath}
\usepackage{microtype}
\usepackage{enumitem}
\usepackage{fancyhdr}
\usepackage[hidelinks]{hyperref}

\allowdisplaybreaks[2]

\theoremstyle{plain}
\newtheorem{theorem}{Theorem}[section]
\newtheorem{lemma}[theorem]{Lemma}
\newtheorem{proposition}[theorem]{Proposition}

\newtheorem{conjecture}[theorem]{Conjecture}
\theoremstyle{definition}
\newtheorem{definition}[theorem]{Definition}
\theoremstyle{remark}

\newcommand{\qbinom}[2]{\genfrac{[}{]}{0pt}{}{#1}{#2}}

\newcommand{\F}{\mathcal F}
\newcommand{\Fs}{\mathcal F^*}

\newcommand{\G}{\mathcal G}
\newcommand{\Gs}{\mathcal G^*}

\newcommand{\A}{\mathcal A}
\newcommand{\Sx}{\mathcal S_x}
\newcommand{\FF}{\mathbb F}

\newcommand{\la}{\lambda}

\hypersetup{
  pdftitle={Cross-intersection and clusters in finite vector spaces},
  pdfsubject={Extremal combinatorics in finite vector spaces},
  pdfauthor={}
}

\DeclarePairedDelimiter\abs{\lvert}{\rvert}%
\DeclarePairedDelimiter\norm{\lVert}{\rVert}%
\newcommand{\paren}[1]{\left( #1 \right)}

\newcommand{\braces}[1]{\left\{ #1 \right\}}

\makeatletter
\let\oldabs\abs
\def\abs{\@ifstar{\oldabs}{\oldabs*}}
\let\oldnorm\norm
\def\norm{\@ifstar{\oldnorm}{\oldnorm*}}
\makeatother

\makeatletter
\renewcommand*\env@matrix[1][*\c@MaxMatrixCols c]{%
  \hskip -\arraycolsep
  \let\@ifnextchar\new@ifnextchar
  \array{#1}}
\makeatother

\NewDocumentCommand{\diff}{ s O{1} o m }{%
  \def\Dop{\IfBooleanTF{#1}{\partial}{\mathrm d}}%
  \def\Var{#4}%
  \ifnum#2=1
    \IfValueTF{#3}
      {\frac{\Dop #3}{\Dop \Var}}
      {\frac{\Dop}{\Dop \Var}}%
  \else
    \IfValueTF{#3}
      {\frac{\Dop^{#2} #3}{\Dop \Var^{#2}}}
      {\frac{\Dop^{#2}}{\Dop \Var^{#2}}}%
  \fi
}

\title{Cross-intersection and clusters in finite vector spaces}
\author{Gabriel Currier, Catherine Gadalova, Charles Ran}

\begin{document}

\maketitle

\begin{abstract}
    In this manuscript, we show vector space analogues of some theorems in extremal set theory. A collection $A_1,\dots,A_d$ of $k$-dimensional subspaces of $V=\FF_q^n$ is called a $d$-cluster if $\cap A_i = 0_V$ and $\dim(A_1 + \dots+A_d) \le 2k$; this is a direct analogue of a similar notion for set systems. In the set systems context, it was conjectured by Mubayi that a collection of $k$-subsets of $\{1,\dots,n\}$ containing no $d$-cluster would be of size no larger than ${n-1 \choose k-1}$. Building on previous work, this conjecture was eventually resolved by the first author. Here, we show the vector space analogue of this theorem. Along the way, we show a strengthened vector space analogue of a cross-intersection theorem of Borg for set systems; the original vector space version is due to Wang and Zhang. This theorem may be of independent interest.
\end{abstract}

\section{Introduction}

The classical Erd\H{o}s-Ko-Rado (EKR) theorem gives a bound on the maximum size of an \emph{intersecting} family of sets.

\begin{theorem}[Erd\H{o}s-Ko-Rado, \cite{EKR}]\label{thm:ekr}
    Let $n \ge 2k$ and let $\mathcal{F}$ be a set of size-$k$ subsets of $\{1,\dots,n\}$. Suppose furthermore that for every $A,B \in \mathcal{F}$ we have $A \cap B \neq \emptyset$. Then we have $|\mathcal{F}| \le {n-1 \choose k-1}$, and if $n > 2k$ and $|\mathcal{F}| = {n-1 \choose k-1}$, then $\mathcal{F}$ consists of all $k$-subsets containing some $x \in \{1,\dots,n\}$.
\end{theorem}

This theorem has seen a remarkable number of extensions and generalizations, and has spawned a whole subfield of extremal set theory (see for example \cite{GodsilMeagher}). One of the more striking features of Theorem~\ref{thm:ekr} is that it has very strong analogies with so-called intersection theorems for other types of objects \cite{CameronKu,EllisFilmusFriedgutTriangles,FranklFurediSequences,FranklWilson,Hsieh,RandsDesigns}. Perhaps the strongest analogy, and one of the most heavily studied, is with vector spaces over finite fields. These theorems will be the topic of the present manuscript, and to introduce them we will need some notation. 

For the remainder of the manuscript, we let $q$ be a prime power and $V$ be an $n$-dimensional vector space over $\mathbb{F}_q$. We write $\qbinom{V}{k}$ to denote the family of $k$-dimensional subspaces of $V$. The \emph{Gaussian binomial coefficients} are defined to be
\[
[n]_q = \frac{q^n - 1}{q - 1}, \qquad \qbinom{n}{k}_q = \frac{[n]_q\cdots[1]_q}{([k]_q\cdots[1]_q)([n-k]_q\cdots[1]_q)} =\prod_{i = 0}^{k - 1} \frac{q^{n - i} - 1}{q^{k - i} - 1}.
\]
When there is no confusion, we omit the subscript $q$. $\qbinom{n}{k}_q$ counts the number of $k$-dimensional subspaces in $\mathbb{F}_q^n$. We call a \textit{line} a subspace of dimension one and a \textit{hyperplane} a subspace of co-dimension one (often relative to a $k$-dimensional subspace). For a line $x \leq V$, we define a \emph{star} with center $x$ to be
\[
\Sx = \braces{A \in \qbinom{V}{k} : x \leq A}.
\]
In general, the number of $k$-dimensional subspaces of $V$ containing some specified $\ell$-dimensional subspace is given by $\qbinom{n-\ell}{k-\ell}$. Thus, a star has $\qbinom{n - 1}{k - 1}$ members. With this notation, we can describe the Erd\H{o}s-Ko-Rado theorem for vector spaces.

\begin{theorem}[Hsieh, Frankl-Wilson, \cite{FranklWilson,Hsieh}]\label{thm:vspace-ekr}
    Let $n \ge 2k$ and $\mathcal{F} \subset \qbinom{V}{k}$. Suppose furthermore that for every $A,B \in \mathcal{F}$ we have $A \cap B \neq 0_V$. Then $|\mathcal{F}| \le \qbinom{n-1}{k-1}$, and if $n > 2k$ we have equality only if $\mathcal{F} = \Sx$ for some line $x \le V$.
\end{theorem}

One very useful generalization of the original EKR theorem for set systems is the following result, due to Borg. 

\begin{theorem}[Borg, \cite{BorgHilton}]\label{thm:borg}
    Let $n \ge 2k$, and let $\mathcal{F}^* \subset\mathcal{F}  \subset {[n] \choose k}$ be such that $A,B \in \F^*$ for any $A,B \in \F$ with $A \cap B = \emptyset$. Then $$|\F^*| + \frac{n}{k}|\F \setminus \F^*| \le {n \choose k},$$ and if $n > 2k$ we have equality only if $\F = \F^* = {[n] \choose k}$ or $\F^* = \emptyset$ and $\F$ consists of all $k$-sets containing some $x \in \{1,\dots,n\}$.
\end{theorem}

One can also state this theorem in terms of cross-intersection: two families $\F$ and $\G$ are said to be \emph{cross-intersecting} if $A \cap B \neq \emptyset$ for every $A \in \F$ and $B \in \G$. Over vector spaces the analogous notion is again that $A \cap B \neq 0_V.$ The condition of Theorem~\ref{thm:borg} is equivalent to $\F$ and $\F \setminus \F^*$ being cross-intersecting.

To recover Theorem~\ref{thm:ekr} from Theorem~\ref{thm:borg} we simply let $\Fs = \emptyset$. Theorem~\ref{thm:borg} has several nice applications and has aided in the solutions of some longstanding conjectures in extremal set theory, see \cite{BorgHilton,CurrierSimplex,Currier}. Our work will concern generalizations of Theorem~\ref{thm:borg} to the vector space context. Such a generalization already exists \cite{WZ}, but the version there turns out to be insufficient for some applications. As such, we will develop a stronger version of this theorem, which will require new proof techniques. In the upcoming section, we will describe this result along with the possible applications.

\subsection{Main results}\label{sec:main_results}

To state our main result, we first introduce some notation. For $D \in \qbinom{V}{k - 1}$, write
\[
d_{\F}(D) = \abs{\{A \in \F : D \leq A\}}.
\]
Following the terminology of Frankl and Wang \cite{FW}, we call $D$ \textit{$\F$-unique} if $d_{\F}(D) = 1$. When there is no ambiguity, we simply call $D$ \textit{unique}. For $A \in \F$, we define
\begin{equation}
    u_{\F}(A) = \abs{\braces{D \in \qbinom{A}{k - 1} : d_{\F}(D) = 1}}, \qquad \lambda_{n, k} = \frac{q^2[n - k]}{[2][k]}.
\end{equation}
$u_{\F}(A)$ is the number of unique hyperplanes contained in $A$. When there is no confusion, we omit the subscripts on $\lambda$. The following is our stronger version of Theorem~\ref{thm:borg} for vector spaces.

\begin{theorem}
[Strengthened weighted intersection inequality]\label{thm:s-intersection}
    Let $\Fs \subset \F \subset \qbinom{V}{k}$ and suppose $A, B \in \Fs$ for any two $A, B \in \F$ with $A \cap B = 0_V$. If $n \geq 2k + 2 \geq 4$, then
\begin{equation}\label{eq:s-intersection}
    \abs{\Fs} + \frac{[n]}{[k]} \abs{\F \setminus \Fs} + \lambda \sum_{A \in \Fs} u_{\F}(A) \leq \qbinom{n}{k}.
\end{equation}
Equality holds precisely when $(\F, \Fs) = (\qbinom{V}{k}, \qbinom{V}{k})$ or $(\F, \Fs) = (\Sx, \emptyset)$ for some line $x \leq V$.
\end{theorem}

The above condition is again equivalent to $\F$ and $\F \setminus \F^*$ being cross-intersecting. Furthermore, as noted before, Theorem~\ref{thm:s-intersection} without the term $\lambda \sum_{A \in \Fs} u_{\F}(A)$ on the left-hand side was proven in \cite{WZ}. There is an analogue of Theorem~\ref{thm:s-intersection} that can be proven for sets as well; however, it is worth noting that the range of $n$ for which this theorem holds is not the same. In fact, the version for sets is false when $k$ is sufficiently large and $n \le 2.4k$, and we only have a proof of the statement when $n$ is at least quadratic in $k$. This is discussed further in Section \ref{sec:conclusions}.

Next, we would like to discuss an application. In extremal set theory, a \emph{$d$-cluster} is a collection of $d$ sets of size $k$, with union of size at most $2k$ and empty intersection. There is an extensive history of studying set systems that contain no $d$-cluster; see for example \cite{Currier,FFCluster,FurediOzkahya2011,Mubayi,Mubayi4,MubayiRamadurai}. The corresponding notion for vector spaces was introduced by the first author and Shahriari~\cite{CS}.

\begin{definition}
    Let $V$ be an $n$-dimensional vector space over $\mathbb{F}_q$. For $d \geq 2$, a \textit{$d$-cluster} is a collection of $d$ distinct subspaces $A_1, \dots, A_d \in \qbinom{V}{k}$ such that
    \[
        \bigcap_{i = 1}^d A_i = 0_V, \qquad \dim(A_1 + \dots + A_d) \leq 2k.
    \]
    A family $\F \subset \qbinom{V}{k}$ is \textit{$d$-cluster-free} if it contains no $d$-cluster.
\end{definition}

Note that a $2$-cluster is simply two $k$-subspaces that intersect trivially, so Theorem~\ref{thm:vspace-ekr} can be thought of as a bound on the size of a family of vector spaces containing no $2$-cluster. In \cite{CS}, they showed that the same star bound holds for a family containing no $3$-cluster, and conjectured that the same should hold for $d$-cluster-free families. We will prove the following theorem, confirming this conjecture.

\begin{theorem}[Cluster theorem]\label{thm:cluster}
    Let $k + 1 \geq d \geq 3$ be integers satisfying $n \geq \frac{dk}{d - 1}$. If $\F \subset \qbinom{V}{k}$ is $d$-cluster-free, then
\begin{equation}\label{eq:cluster}
    \abs{\F} \leq \qbinom{n - 1}{k - 1}.
\end{equation}
    Equality holds if and only if $\F = \Sx$ for some line $x \leq V$.
\end{theorem}

Note that this is the direct $q$-analog of a conjecture made originally by Mubayi~\cite{Mubayi} and proved by Currier~\cite{Currier}. 

The analogue of Theorem~\ref{thm:cluster} for set systems was proven using Theorem~\ref{thm:borg} in \cite{Currier}. As noted before, a direct generalization of this approach does not appear to work; in particular, the vector space version of Theorem~\ref{thm:borg} due to Wang and Zhang \cite{WZ} is not enough to complete the corresponding inductive argument. As such, we will need the full power of Theorem~\ref{thm:s-intersection} to complete the proof.

In the upcoming sections, we'll prove our main result. In Section~\ref{sec:intersection}, we'll give a simple proof of Wang and Zhang's version of Theorem~\ref{thm:borg} and discuss a quick application. In Section~\ref{sec:s-intersection}, we will prove Theorem~\ref{thm:s-intersection}; this will serve as the base of the induction executed in Section~\ref{sec:proof}, where we prove Theorem~\ref{thm:cluster}.

\section{Weighted intersection and cross-intersection}\label{sec:intersection}

The following weaker version of Theorem~\ref{thm:s-intersection} is due originally to Wang and Zhang \cite{WZ}. Here, we give a very simple proof.

\begin{theorem}[Weighted intersection inequality]\label{thm:w-intersection}
    Let $n \geq 2k \geq 2$ and $\Fs \subset \F \subset \qbinom{V}{k}$. Suppose that $A, B \in \Fs$ for any two $A, B \in \F$ with $A \cap B = 0_V$; equivalently, $\F \setminus \Fs$  and $\F$ are cross-intersecting. Then
\begin{equation}\label{eq:w-intersection}
    \abs{\Fs} + \frac{[n]}{[k]} \abs{\F \setminus \Fs} \leq \qbinom{n}{k}.
\end{equation}
\end{theorem}

\begin{proof}
    For any line $x \leq V$, the family
    $(\F \setminus \Fs) \cup (\Fs \cap \Sx)$
    is intersecting. By Theorem~\ref{thm:vspace-ekr},
    \begin{equation*}
        \abs{\F \setminus \Fs} + \abs{\Fs \cap \Sx} \leq \qbinom{n - 1}{k - 1}.
    \end{equation*}
    Summing over all lines $x \leq V$,
    \begin{equation*}
        [n] \abs{\F \setminus \Fs} + [k] \abs{\Fs} \leq [n] \qbinom{n - 1}{k - 1} = [k] \qbinom{n}{k}.
    \end{equation*}
    Dividing by $[k]$ yields the desired inequality.
\end{proof}

We note that this proof works for set systems as well, and so gives another very simple proof of the inequality in Theorem~\ref{thm:borg} from Theorem~\ref{thm:ekr}. Theorem~\ref{thm:w-intersection} can be used to naturally derive a $q$-analogue of a cross-intersection theorem by Hilton~\cite{Hilton} using the same argument as Borg~\cite{BorgHilton}. This was observed already by Wang and Zhang \cite{WZ}, but we include a proof for completeness.

\begin{theorem}[Hilton-type cross-intersection theorem]\label{thm:hilton}
Let $n \geq 2k \geq 2$ and $m \geq 1$. If $\A_1, \dots, \A_m \subset \qbinom{V}{k}$ are pairwise cross-intersecting, then
\begin{equation}\label{eq:hilton}
\sum_{i = 1}^m \abs{\A_i} \leq \max\braces{\qbinom{n}{k}, m \qbinom{n - 1}{k - 1}}.
\end{equation}
Both alternatives are attainable.
\end{theorem}

\begin{proof}
    For a family $\F \subset \qbinom{V}{k}$, we write
    \begin{equation*}
        \Fs = \braces{A \in \F : A \cap B = 0_V \text{ for some } B \in \F}.
    \end{equation*}
    Put $\A = \bigcup_{i = 1}^m \A_i$. By cross-intersection, we have $\A^* = \bigcup_{i = 1}^m \A_i^*$ and $\A \setminus \A^* = \bigcup_{i = 1}^m \paren{\A_i \setminus \A_i^*}$.

    Suppose $\A_i^* \cap \A_j^* \not = \emptyset$ for some $i \not = j$. Choose $A \in \A_i^* \cap \A_j^*$ and $B \in \A_i$ such that $A \cap B = 0_V$. Since $A \in \A_j$, this contradicts the cross-intersection property. Therefore, the families $\A_1^*, \dots, \A_m^*$ are pairwise disjoint. By Theorem~\ref{thm:w-intersection},
    \begin{align*}
        \sum_{i = 1}^m \abs{\A_i}
        &= \sum_{i = 1}^m \abs{\A_i^*} + \sum_{i = 1}^m \abs{\A_i \setminus \A_i^*} \\
        &\leq \abs{\A^*} + m \abs{\A \setminus \A^*} \\
        &\leq \qbinom{n}{k} + \paren{m - \frac{[n]}{[k]}} \abs{\A \setminus \A^*}.
    \end{align*}
    When $m \leq \frac{[n]}{[k]}$, we immediately obtain $\sum_{i = 1}^m \abs{\A_i} \leq \qbinom{n}{k}$. When $m > \frac{[n]}{[k]}$, since $\A \setminus \A^*$ is intersecting, Theorem~\ref{thm:vspace-ekr} gives
    \begin{equation*}
        \sum_{i = 1}^m \abs{\A_i} \leq \qbinom{n}{k} + \paren{m - \frac{[n]}{[k]}} \qbinom{n - 1}{k - 1} = m \qbinom{n - 1}{k - 1}.
    \end{equation*}
    The two alternatives are attained by taking $\A_1 = \qbinom{V}{k}$ and all remaining families empty, or by taking $\A_1 = \dots = \A_m = \Sx$ for some line $x \leq V$, respectively.
\end{proof}

\section{A strengthened weighted intersection inequality}\label{sec:s-intersection}

In this section, we will prove Theorem~\ref{thm:s-intersection}. Our proof is based on the vector space Hilton--Milner theorem \cite{HM}, which gives a stability result for the vector space EKR theorem. That is, it says that an intersecting family that is sufficiently large must be contained in a star. Thus, we will be able to divide the proof into two cases. First, when $\F \setminus \F^*$ is sufficiently large, we can easily show that all of $\F$ must be contained in a star, and this added structure vastly simplifies the proof. On the other hand, if $\F \setminus \F^*$ is small we can complete the proof with a series of straightforward counting arguments.

In Section~\ref{ssec:hm-cases}, we will establish some auxiliary arguments necessary to establish the proof when $\F \setminus \F^*$ is small or $\F$ is contained in a star. In Section~\ref{ssec:hm}, we will use these to complete the proof of Theorem~\ref{thm:s-intersection}.

\subsection{Special cases}\label{ssec:hm-cases}

We begin with a useful incidence estimate bounding the number of unique hyperplanes. For the remainder of the manuscript, we use $\F^C$ to denote $\qbinom{V}{k}\setminus \F$.

\begin{lemma}[Incidence bound for unique hyperplanes]\label{lem:u-bound}
If $1 \leq k < n$ and $\F \subset \qbinom{V}{k}$, then
\begin{equation}
    \sum_{A \in \F} u_{\F}(A) \leq \frac{[k]}{q[n - k]}|\F^C|. \label{eq:unique-shadow}
\end{equation}
In particular,
\begin{equation}
    \abs{\F} + \lambda_{n,k} \sum_{A \in \F} u_{\F}(A) \leq \abs{\F} + \frac{q}{[2]}|\F^C| \leq \qbinom{n}{k},\label{eq:unique-shadow-2}
\end{equation}
with equality in the last bound only when $\F = \qbinom{V}{k}$.
\end{lemma}

\begin{proof}
    $\sum_{A \in \F} u_{\F}(A)$ counts the number of $\F$-unique spaces in $\qbinom{V}{k-1}$; we note first that any such space must be contained in exactly $[n-k+1]-1 = q[n-k]$ elements of $\F^C$. Furthermore, each element of $\F^C$ will contain precisely $\qbinom{k}{k-1}=[k]$ elements of $\qbinom{V}{k-1}$. Thus, a double counting argument gives us \[|\F^C|[k] \geq \paren{\sum_{A \in \F} u_{\F}(A)} q[n-k],\] and rearranging gives us (\ref{eq:unique-shadow}). The remaining claim (\ref{eq:unique-shadow-2}) follows from the fact that
\[
 \la_{n,k}\frac{[k]}{q[n-k]}=\frac q{[2]}<1.
\]
\end{proof}

We will also need the following elementary count. If $U \in \qbinom{V}{a}$, then the number of elements of $\qbinom{V}{b}$ disjoint from $U$ is
\begin{equation}\label{eq:count-disjoint}
    q^{ab} \qbinom{n - a}{b}.
\end{equation}

\begin{lemma}\label{lem:hm-star}
    Suppose $n \geq 2k \geq 4$, and $\Fs \subset \F \subset \Sx$ for some line $x \leq V$. Then \eqref{eq:s-intersection} holds, with equality if and only if $(\F, \Fs) = (\Sx, \emptyset)$.
\end{lemma}

\begin{proof}
    For any $A \in \F$, its $q^{k - 1}$ hyperplanes $D < A$ avoiding $x$ are unique. Its unique hyperplanes containing $x$ correspond to the unique hyperplanes of the quotient family $\F/x$. Thus, Lemma~\ref{lem:u-bound} gives
    \begin{align*}
        \sum_{A \in \Fs} u_{\F}(A) &= q^{k - 1} \abs{\Fs} + \sum_{A \in \Fs/x} u_{\F/x}(A) \\
        &\leq q^{k - 1} \abs{\Fs} + \sum_{A \in \F/x} u_{\F/x}(A) \\
        &\leq q^{k - 1} \abs{\Fs} + \frac{[k - 1]}{q[n - k]}\paren{\qbinom{n - 1}{k - 1} - \abs{\F}}. 
    \end{align*}
    Therefore, 
    \begin{align*}
        &\abs{\Fs} + \frac{[n]}{[k]}\abs{\F \setminus \Fs}
        + \lambda \sum_{A \in \Fs} u_{\F}(A) \\
        &\leq \frac{[n]}{[k]} \abs{\F}
        - \frac{1}{[2]}\paren{\frac{[n]}{[k]} - 1}\abs{\Fs}
        + \frac{q[k - 1]}{[2][k]}
        \paren{\qbinom{n - 1}{k - 1} - \abs{\F}} \\
        &\leq \frac{[n]}{[k]}\qbinom{n - 1}{k - 1}
        = \qbinom{n}{k}.
    \end{align*}
    Here we used
    $\lambda q^{k - 1} = \frac{q}{[2]}
    \paren{\frac{[n]}{[k]} - 1}$
    and $\lambda \frac{[k - 1]}{q [n - k]} = \frac{q[k - 1]}{[2][k]} < \frac{[n]}{[k]}$.
    Equality forces $\Fs = \emptyset$ and
    $\abs{\F} = \qbinom{n - 1}{k - 1}$,
    hence $\F = \Sx$.
\end{proof}

The following quantity will be useful. 
\begin{equation}
    \Delta = \Delta_{n, k} = q^{k(k - 1)} \qbinom{n - k - 1}{k - 1}.
\end{equation}

\begin{lemma}\label{lem:hm-small}
    Suppose $n \geq 2k$, $\Fs \subset \F \subset \qbinom{V}{k}$, and every pair of disjoint members of $\F$ is contained in $\Fs$. If
    \begin{equation*}
        0 < \abs{\F \setminus \Fs} < \frac{\Delta}{[2]},
    \end{equation*}
    then \eqref{eq:s-intersection} holds and the inequality is strict.
\end{lemma}

\begin{proof}
    Choose $B \in \F \setminus \Fs$. Since $B$ intersects every member of $\F$, by \eqref{eq:count-disjoint},
    \begin{equation*}
        |\F^C|
        \geq q^{k^2} \qbinom{n - k}{k}
        = \paren{\frac{[n]}{[k]} - 1} \Delta.
    \end{equation*}
    Hence, by the hypothesis,
    \begin{equation*}
        \paren{\frac{[n]}{[k]} - 1}\abs{\F \setminus \Fs}
        < \frac{|\F^C|}{[2]} .
    \end{equation*}
    On the other hand, Lemma~\ref{lem:u-bound} gives
    \begin{equation*}
        \lambda_{n, k} \sum_{A \in \Fs} u_{\F}(A)
        \leq \frac{q}{[2]} |\F^C|.
    \end{equation*}
    Adding these inequalities and using $[2] = q + 1$ yields
    \begin{equation*}
        \abs{\Fs} + \frac{[n]}{[k]} \abs{\F \setminus \Fs}
        + \lambda_{n, k} \sum_{A \in \Fs}u_{\F}(A)
        < \qbinom{n}{k},
    \end{equation*}
    as desired.
\end{proof}

\subsection{Proof of Theorem~\ref{thm:s-intersection}}\label{ssec:hm}

We make use of the following consequence of the vector space Hilton--Milner theorem \cite[Theorem~1.4]{HM}: if $k \geq 3$ and $n \geq 2k + 2$, an intersecting family larger than
\begin{equation*}
    T = T_{n, k} = \qbinom{n - 1}{k - 1} - \Delta + q^k
\end{equation*}
shares a common line $x \leq V$. We will also require the fact that
\begin{equation}\label{eq:hm-bound}
    T < \frac{\Delta}{[2]}
\end{equation}
in the range $k \geq 3$ and $n \geq 2k + 2$. We prove \eqref{eq:hm-bound} in Appendix~\ref{app:hm-bound}.
\begin{proof}[Proof of Theorem~\ref{thm:s-intersection}]
    First suppose $k \geq 3$. The case $\F \setminus \Fs = \emptyset$ follows from Lemma~\ref{lem:u-bound}. If $0 < \abs{\F \setminus \Fs} \leq T$, the result follows from Lemma~\ref{lem:hm-small} and \eqref{eq:hm-bound}.

    It remains to consider $\abs{\F \setminus \Fs} > T$. By the Hilton--Milner theorem, $\F \setminus \Fs \subset \Sx$ for some line $x$. Suppose some $A \in \Fs$ does not contain $x$. Applying \eqref{eq:count-disjoint} in $V/x$, there are exactly $\Delta$ members of $\Sx$ disjoint from $A$. Since $A$ intersects every member of $\F \setminus \Fs$, we obtain
    \begin{equation}
        \abs{\F \setminus \Fs} \leq \qbinom{n - 1}{k - 1} - \Delta,
    \end{equation}
    a contradiction. Thus, $\F \subset \Sx$, and Lemma~\ref{lem:hm-star} completes the case $k \geq 3$.

    It remains to consider $k \leq 2$. As before, the case $\F \setminus \Fs = \emptyset$ follows from Lemma~\ref{lem:u-bound}. For $k = 1$, if $\F \setminus \Fs$ is nonempty, then $\F$ must consist of a single line and $\Fs = \emptyset$, giving the desired equality case.

    Now suppose $k = 2$. If $\F$ is intersecting, using $u_{\F}(A) \leq [2]$ and $\lambda_{n,2}[2] = \frac{[n]}{[2]} - 1$, we obtain
    \begin{align*}
        \abs{\Fs} + \frac{[n]}{[2]}\abs{\F \setminus \Fs} + \lambda_{n,2} \sum_{A \in \Fs} u_{\F}(A)
        &\leq \frac{[n]}{[2]}\abs{\F} \\
        &\leq \qbinom{n}{2},
    \end{align*}
    where the last inequality follows from Theorem~\ref{thm:vspace-ekr}, with equality only when $\F = \Sx$ for some line $x$. In this case, $u_{\F}(A) = q < [2]$ for every $A \in \F$, so equality also forces $\Fs = \emptyset$.

    Otherwise, choose disjoint members $B, C \in \F$. Every $A \in \F \setminus \Fs$ intersects both $B$ and $C$, so $A = (A \cap B) + (A \cap C)$, where both intersections are lines. Since $\F \setminus \Fs$ is intersecting, any two of its members have the same intersection with $B$ or the same intersection with $C$. Thus, either all members of $\F \setminus \Fs$ have the same intersection with $B$, or all have the same intersection with $C$. In either case,
    \begin{equation*}
        \abs{\F \setminus \Fs} \leq [2] < q^2 \leq \frac{\Delta}{[2]}.
    \end{equation*}
    The result follows from Lemma~\ref{lem:hm-small}, with strict inequality.
\end{proof}

\section{Proof of Theorem~\ref{thm:cluster}}\label{sec:proof}

In this section, we will prove Theorem~\ref{thm:cluster}. For $n \geq 2k + 1$, we prove a stronger weighted inequality by induction on $d$, using Theorem~\ref{thm:s-intersection} as the base case. The strategy is to pass to the quotient space $V/x$ for each line $x \leq V$ and consider $(d - 1)$-clusters in the resulting families, similar to the approach of the first author~\cite{Currier} for set systems. However, unlike in set systems, Theorem~\ref{thm:w-intersection} is insufficient to complete the induction. It is the additional term involving unique hyperplanes in Theorem~\ref{thm:s-intersection} that allows us to do so; see the note after equation (\ref{line:convex}). In Section~\ref{ssec:proof-induction}, we carry out the induction, and in Section~\ref{ssec:proof-equality}, we characterize equality and combine our result with the known result for $n \leq 2k$ to complete the proof.

We first introduce some auxiliary definitions and results. Let $\Fs \subset \F \subset \qbinom{V}{k}$. For $A \in \F$, define
\begin{equation}
    K_{\F}(A) = \bigcap \braces{D \in \qbinom{A}{k - 1} : d_{\F}(D) \geq 2}.
\end{equation}
When every hyperplane of $A$ is unique, we put $K_{\F}(A) = A$. Write $s(A) = \dim K_{\F}(A)$. When there is no confusion we omit the subscript. Since every hyperplane in $A$ that does not contain $K(A)$ is unique, we have
\begin{equation}
    u_{\F}(A) \geq [k] - [k - s(A)].
\end{equation}
For each line $x \leq V$, we define the quotient families
\begin{align}
    &\G_x = \{A/x : A \in \F, x \leq A\} \\
    &\Gs_x = \braces{A/x : A \in \F, x \leq A, \text{ and either $A \in \Fs$ or $x \leq K(A)$}},
\end{align}
where $\Gs_x \subset \G_x \subset \qbinom{V/x}{k - 1}$.

\begin{lemma}[Lifting lemma]\label{lem:lifting}
    Suppose $n \geq 2k$, $3 \leq d \leq k + 1$, and let $\Fs \subset \F \subset \qbinom{V}{k}$ be such that every $d$-cluster in $\F$ is contained in $\Fs$. Then, every $(d - 1)$-cluster of $\G_x$ is contained in $\Gs_x$.
\end{lemma}
\begin{proof}
    Suppose $A_1/x, \dots, A_{d - 1}/x$ form a $(d - 1)$-cluster of $\G_x$. Put $U = A_1 + \dots + A_{d - 1}$. Then,
    \begin{equation*}
        \bigcap_{i = 1}^{d - 1} A_i = x, \qquad \dim U = 1 + \dim (U/x) \leq 2k - 1.
    \end{equation*}
     For the sake of contradiction, assume that $A_1/x \not \in \Gs_x$. Then $A_1 \not \in \Fs$ and $x \not \leq K(A_1)$. Hence we may choose a non-unique hyperplane $D \leq A_1$ with $x \not \leq D$, and choose $B \in \F \setminus \{A_1\}$ such that $D \leq B$. If $x \leq B$, then $A_1 = D + x \leq B$, forcing $A_1 = B$. Thus, $x \not \leq B$. Consider the family $A_1, \dots, A_{d - 1}, B$ in $\F$. We have
     \begin{equation*}
         B \cap \bigcap_{i = 1}^{d - 1} A_i = B \cap x = 0_V. 
     \end{equation*}
     Moreover, since $D \leq U \cap B$, 
     \begin{equation*}
         \qquad \dim(U + B) = \dim U + \dim B - \dim (U \cap B) \leq 2k - 1 + k - (k - 1) = 2k.
     \end{equation*}
     Therefore, $A_1, \dots, A_{d - 1}, B$ form a $d$-cluster in $\F$, and $A_1 \not \in \Fs$, contradicting the assumption that all $d$-clusters in $\F$ must be contained in $\Fs$.
\end{proof}

\subsection{Quotient induction for clusters}\label{ssec:proof-induction}

\begin{proposition}\label{prop:induction}
    Suppose $n \geq 2k + 1$, $3 \leq d \leq k + 1$, and let $\Fs \subset \F \subset \qbinom{V}{k}$ be such that every $d$-cluster in $\F$ is contained in $\Fs$. Then,
    \begin{equation}\label{eq:induction}
        \abs{\Fs} + \frac{[n]}{[k]} \abs{\F \setminus \Fs} + \lambda_{n, k} \sum_{A \in \Fs} u_{\F}(A) \leq \qbinom{n}{k}.
    \end{equation}
\end{proposition}
\begin{proof}
    We induct on $d$, simultaneously for all appropriate $n$ and $k$. For every line $x \leq V$, Lemma~\ref{lem:lifting} gives us quotient families $\Gs_x \subset \G_x \subset \qbinom{V/x}{k - 1}$ such that every $(d - 1)$-cluster in $\G_x$ is contained in $\Gs_x$. When $d \geq 4$, we may appeal to our inductive hypothesis. When $d = 3$, this means every pair of disjoint members of $\G_x$ is contained in $\Gs_x$. Moreover, $n - 1 \geq 2(k - 1) + 2 \geq 4$, so we may apply Theorem~\ref{thm:s-intersection} to $\Gs_x \subset \G_x$.

    In any case, for every line $x \leq V$, we have
    \begin{equation}
        \abs{\Gs_x} + \frac{[n - 1]}{[k - 1]} \abs{\G_x \setminus \Gs_x} + \lambda' \sum_{B \in \Gs_x} u_{\G_x}(B) \leq \qbinom{n - 1}{k - 1},\label{eq:induction-quotient}
    \end{equation}
    where we put $\lambda' = \lambda_{n - 1, k - 1}$. Summing over all lines $x \leq V$ yields
    \begin{equation}\label{eq:induction-sum}
        \paren{\frac{[n - 1]}{[k - 1]} - 1} \sum_x \abs{\G_x \setminus \Gs_x} + \lambda' \sum_x \sum_{B \in \Gs_x} u_{\G_x}(B) \leq [n]\qbinom{n - 1}{k - 1} - [k] \abs{\F}.
    \end{equation}
    Here we use $[k] \abs{\F} = \sum_x \abs{\G_x}$. We now estimate the two sums on the left--hand side of \eqref{eq:induction-sum}.

    For any $A \in \F$ and line $x \leq A$, recall that $A/x$ is in $\G_x \setminus \Gs_x$ if and only if $A \in \F \setminus \Fs$ and $x \not \leq K(A)$. Therefore,
    \begin{equation*}
        \sum_x \abs{\G_x \setminus \Gs_x} = \sum_{A \in \F \setminus \Fs} \paren{[k] - [s(A)]}.
    \end{equation*}
    For the second sum of \eqref{eq:induction-sum}, first observe that for any $A \in \F$, line $x$ and hyperplane $D \in \qbinom{V}{k - 1}$ such that $x \leq D < A$, we have
    \begin{equation*}
        D/x \text{ is $\G_x$-unique} \iff D \text{ is $\F$-unique}.
    \end{equation*}
    Therefore, by changing the order of summation and using the uniqueness correspondence,
    \begin{align*}
        \sum_x \sum_{B \in \Gs_x} u_{\G_x}(B) &= \sum_{A \in \Fs} u_{\F}(A) [k - 1] + \sum_{A \in \F \setminus \Fs}~\sum_{\substack{x \leq K(A) \\ \dim x = 1}}~u_{\G_x}(A/x) \\
        &\geq [k - 1] \sum_{A \in \Fs} u_{\F}(A) + \sum_{A \in \F \setminus \Fs} [s(A)] \paren{[k - 1] - [k - s(A)]}.
    \end{align*}
    For $A \in \Fs$, each $\F$-unique hyperplane $D < A$ is counted once for each of its $[k - 1]$ lines $x \leq D$. For $A \in \F \setminus \Fs$ and $x \leq K(A)$, every hyperplane $D \leq A$ containing $x$ but not $K(A)$ is unique, giving the lower bound above.

    Substituting these estimates into \eqref{eq:induction-sum}, we see that to deduce \eqref{eq:induction} from \eqref{eq:induction-sum}, it remains to show that for every $A \in \F \setminus \Fs$,
    \begin{equation}
        \paren{\frac{[n - 1]}{[k - 1]} - 1} \paren{[k] - [s]} + \lambda' [s] \paren{[k - 1] - [k - s]} \geq [n] - [k],\label{line:convex}
    \end{equation}
    where we write $s = s(A)$. Note that the first term on the left--hand side is strictly decreasing in $s$ and equals the right--hand side when $s = 1$. Thus, Theorem~\ref{thm:w-intersection} is insufficient to complete the induction and the additional term involving $u_{\F}$ is necessary when $s \geq 2$.
    
    When $s = 0$, $[s] = 0$ and
    \begin{equation}
        \paren{\frac{[n - 1]}{[k - 1]} - 1} [k] - \paren{[n] - [k]} = \frac{q^{k - 1} [n - k]}{[k - 1]} > 0. \label{eq:s-zero}
    \end{equation}
    When $s \geq 1$,
    \begin{align*}
        &\paren{\frac{[n - 1]}{[k - 1]} - 1} \paren{[k] - [s]} + \lambda' [s] \paren{[k - 1] - [k - s]} - ([n] - [k]) \\
        &= \frac{[s - 1][n - k]}{[k - 1]} \paren{\frac{q^{k - s + 2} [s]}{[2]} -  q^k} \geq 0.
    \end{align*}
    The inequality is immediate for $s = 1$ as $[s - 1] = 0$, and for $s \geq 2$, it follows from $[s] \geq q^{s - 2}[2]$.
    
    Consequently, \eqref{eq:induction-sum} gives
    \begin{equation*}
        ([n] - [k]) \abs{\F \setminus \Fs} + \lambda' [k - 1] \sum_{A \in \Fs} u_{\F}(A) \leq [n] \qbinom{n - 1}{k - 1} - [k] \abs{\F}.
    \end{equation*}
    Using $\lambda' [k - 1] = \lambda_{n, k} [k]$ and $[n] \qbinom{n - 1}{k - 1} = [k] \qbinom{n}{k}$, we obtain \eqref{eq:induction} upon division by $[k]$.
\end{proof}

\subsection{Characterizing equality}\label{ssec:proof-equality}

\begin{proposition}\label{prop:equality}
    Under the hypothesis of Proposition~\ref{prop:induction}, equality holds in \eqref{eq:induction} if and only if
    \begin{equation*}
        \F = \Fs = \qbinom{V}{k} \qquad \text{or} \qquad \F = \Sx,~\Fs = \emptyset
    \end{equation*}
    for some line $x \leq V$.
\end{proposition}
\begin{proof}
    We again induct on $d$, simultaneously for all appropriate $n$ and $k$. If $\Fs = \F$, then Lemma~\ref{lem:u-bound} forces $\F = \qbinom{V}{k}$. Henceforth assume there exists some $A \in \F \setminus \Fs$. Equality in \eqref{eq:induction} forces equality in every quotient inequality and every estimate used in its proof. In particular, \eqref{eq:s-zero} forces $s(A) \geq 1$.
    
    Choose a line $x \leq K(A)$. Then equality must hold in \eqref{eq:induction-quotient}. As $\Gs_x$ contains $A/x$, it is nonempty, so the induction hypothesis (or the equality case for Theorem~\ref{thm:s-intersection} when $d = 3$) forces $\G_x = \Sx/x$. Thus $\Sx \subset \F$. 
    
    Suppose $\F \neq \Sx$. For arbitrary $A_1 \in \Sx$ and $B \in \F \setminus \Sx$, extend $A_1 + B$ to a $2k$-space $C$ and choose further distinct $A_2, \dots, A_{d - 1} \in \Sx \cap \qbinom{C}{k}$ such that $A_1 \cap A_2 = x$. Since $x \nleq B$, the subspaces $B, A_1, \dots, A_{d - 1}$ form a $d$-cluster containing $A_1$ and $B$. This implies $\Fs = \F$, a contradiction. Therefore $\F = \Sx$.

    Every member of $\F = \Sx$ contains exactly $q^{k - 1}$ unique hyperplanes. Therefore, the left--hand side of \eqref{eq:induction} equals
    \begin{equation*}
        \qbinom{n}{k} - \frac{1}{[2]} \paren{\frac{[n]}{[k]} - 1} \abs{\Fs}.
    \end{equation*}
    Since equality holds, we conclude that $\Fs = \emptyset$.
\end{proof}

\begin{proof}[Proof of Theorem~\ref{thm:cluster}]
    Suppose $n \leq 2k$. If $\abs{\F} < d$, the bound is immediate. Otherwise, as the span condition in the definition of a $d$-cluster is automatic, $\F$ is $d$-wise intersecting. By the vector space $d$-wise EKR theorem of Chowdhury and Patk\'os~\cite[Theorem~1.5]{CP},
    \begin{equation*}
        \abs{\F} \leq \qbinom{n - 1}{k - 1},
    \end{equation*}
    with equality only when $\F = \Sx$ for some line $x \leq V$.

    For $n \geq 2k + 1$, applying Proposition~\ref{prop:induction} with $\Fs = \emptyset$ gives the same bound. The equality characterization follows from Proposition~\ref{prop:equality}.
\end{proof}

\section{Concluding remarks}\label{sec:conclusions}

We suspect similar techniques can be used on problems for so-called $d$-simplices, as in \cite{CurrierSimplex}. These were defined for vector spaces as $(d,1)$-simplices in \cite{ZhangCaoLuSong2026}. For completeness, we make the following definitions.
\begin{definition}
    Let $V$ be an $n$-dimensional vector space over $\mathbb{F}_q$. For $d \geq 2$, a \textit{$d$-simplex} is a collection of $d$ distinct subspaces $A_1, \dots, A_d \in \qbinom{V}{k}$ such that
    \[
        \bigcap_{i = 1}^d A_i = 0_V, \qquad \bigcap_{i \neq j} A_i \neq 0_V
    \]
    for each $1 \le j \le d$. If $A_1,\dots,A_d$ are both a $d$-simplex and a $d$-cluster, we say that they form a $d$-simplex-cluster.
\end{definition}

Note that in the literature, such a collection is often called a $(d-1)$-simplex, rather than a $d$-simplex. However, for consistency with our definition of $d$-clusters, we define it as above. Now, we conjecture the following.

\begin{conjecture}\label{conj:simp_clust}
    Let $k + 1 \geq d \geq 3$ be integers satisfying $n \geq \frac{dk}{d - 1}$. If $\F \subset \qbinom{V}{k}$ is $d$-simplex-free or $d$-simplex-cluster-free, then
\begin{equation}
    \abs{\F} \leq \qbinom{n - 1}{k - 1}
\end{equation}
    where equality holds if and only if $\F = \Sx$ for some line $x \leq V$.
\end{conjecture}

The corresponding conjectures in sets were made by Erd\H{o}s, Chv\'atal, and Keevash and Mubayi in \cite{Chvatal,Erdos1971Topics,KeevashMubayi}. The simplex version of the conjecture was studied in a variety of papers \cite{FranklSimplex,FranklFurediTuran, LifshitzSimplexCluster,KellerLifshitzSimplex} for large $n$. In \cite{MubayiVerstraeteTriangles} it was resolved completely for $d=3$, and both conjectures were resolved for all but small values of $n$ in \cite{CurrierSimplex}. Very recently, solutions for the remaining values were announced for both problems in \cite{HuangSimplex,WuFengSimplexCluster}. We suspect that the techniques introduced in this paper may be useful in attacking Conjecture~\ref{conj:simp_clust}.

\subsection{Theorem \ref{thm:s-intersection} in set systems}

In Section~\ref{sec:main_results}, it was remarked that a version of Theorem~\ref{thm:s-intersection} is true for set systems as well, but for a different range of $n$. To clarify, the correspond bound for set systems would be the following.

\begin{equation}\
    \abs{\Fs} + \frac{n}{k} \abs{\F \setminus \Fs} + \frac{n-k}{2k} \sum_{A \in \Fs} u_{\F}(A) \leq {n \choose k}
\end{equation}

 where, again, $\F$ and $\F \setminus \F^*$ are cross-intersecting. The proof that we give in Section~\ref{sec:s-intersection} works in this context essentially verbatim; the primary sticking point is that we require that 
\begin{equation*}
    {n-1 \choose k-1} - {n-k-1 \choose k-1} + 1=T < \frac{\Delta}{2} = \frac{\binom{n-k-1}{k-1}}{2}.
\end{equation*}
This can be verified to hold when, for example, $n \ge 3 k^2$. We note, however, that the full range shown for Theorem~\ref{thm:s-intersection} does not actually hold in set systems; in fact, we can show a counterexample for any $n < (1+\sqrt{2})k-1$. Determining the exact range where this theorem holds remains an open problem.

We now describe the counterexample for $n < (1+\sqrt{2})k-1$. Let $\mathcal{F} = \{A \in {[n] \choose k} : 1 \in A \text{ or } \{2,3\} \subset A\},$ and let $\mathcal{F} \setminus \F^* :=\{A \in \mathcal{F} : 1 \in A \text{ and } A \cap \{2,3\} \neq \emptyset\}.$ We observe 
\begin{equation*}
    |\mathcal{F}^*| = {n-3 \choose k-1} + {n-3 \choose k-2}
\end{equation*}
and 
\begin{equation*}
    |\mathcal{F}\setminus \mathcal{F}^*| = {n-1 \choose k-1} - {n-3 \choose k-1}
\end{equation*}
and
\begin{equation*}
    \sum_{A \in \mathcal{F}^*}u_\mathcal{F}(A) = {n-3 \choose k-1}
\end{equation*}
where, to see the final equality we observe that the members of $\mathcal{F}^*$ containing $1$ and avoiding $\{2,3\}$ will each have exactly one unique $(k-1)$-subset, and other members of $\mathcal{F}^*$ will have none. Then, in order for a set-version of Theorem~\ref{thm:s-intersection} to hold, we would need to have 
\begin{equation*}
    {n-3 \choose k-1} + {n-3 \choose k-2} + \frac{n}{k}\left({n-1 \choose k-1} - {n-3 \choose k-1}\right) + \frac{n-k}{2k}{n-3 \choose k-1} - {n \choose k} \leq 0
\end{equation*}
which simplifies to
\begin{equation*}
    \frac{2k(k-1) - (n-k)(n-k-1)}{2k(n-k-1)}{n-3 \choose k-1} \leq 0,
\end{equation*}
and thus the theorem fails if $2k(k-1) > (n-k)(n-k-1)$. This holds whenever $n \le (1+\sqrt{2})k-1$.

\section*{Acknowledgments}

We would like to thank Yuveshen Mooroogen for organizing the UBC SRP, where this research was started.

{\bfseries Statement on generative AI usage:} This manuscript was written in its entirety by the authors, without the use of generative AI. The high level ideas, in particular the statement of Theorem~\ref{thm:s-intersection} and the inductive argument of Section~\ref{sec:proof}, are also due to the authors, without the assistance of AI. However, the proof of Theorem~\ref{thm:s-intersection}, and in particular the idea to use the Hilton-Milner theorem to significantly simplify this proof, are due to ChatGPT. Various models of ChatGPT were also used for proofreading and editing, as well as for less central proofs, such as the short proof of Theorem~\ref{thm:w-intersection}. Any AI input was carefully checked and rewritten by the authors, who take full responsibility for the content of this manuscript.

\appendix
\section{The inequality for Hilton--Milner}\label{app:hm-bound}

\begin{lemma}
    Suppose $k \geq 3$ and $n \geq 2k + 2$. Then \eqref{eq:hm-bound} holds. That is, $T < \frac{\Delta}{[2]}$.
\end{lemma}
We give a short combinatorial proof of the inequality, which can also be established using elementary estimates for Gaussian coefficients.
\begin{proof}
    Fix a line $x$ and a $k$-space $A$ not
    containing $x$. Applying \eqref{eq:count-disjoint} in $V/x$, we see that $\Delta$ counts the members of $\Sx$ disjoint from $A$. Counting the members of $\Sx$ intersecting $A$ according to a line in their intersection,
    \begin{equation*}
        \qbinom{n - 1}{k - 1} - \Delta \leq [k]\qbinom{n - 2}{k - 2} = \frac{[k][k - 1]}{[n - 1]}\qbinom{n - 1}{k - 1}.
    \end{equation*}
    For $n \geq 2k + 2$ and $q \geq 2$, a direct calculation gives
    \begin{equation*}
        [n - 1] \geq [2k + 1] > (q + 2)[k][k - 1] + (q + 1)q^k.
    \end{equation*}
    Since $\qbinom{n - 1}{k - 1} \geq [n - 1]$, it follows that
    \begin{align*}
        &(q + 2) \paren{\qbinom{n - 1}{k - 1} - \Delta} + (q + 1)q^k \\
        &\leq \frac{(q + 2)[k][k - 1] + (q + 1) q^k}{[n - 1]} \qbinom{n - 1}{k - 1} \\
        &< \qbinom{n - 1}{k - 1}.
    \end{align*}
    Rearranging gives $(q + 1) T < \Delta$, as desired.
\end{proof}

\newpage 

\bibliographystyle{abbrv}
\bibliography{references}

\end{document}